\documentclass[11pt,a4paper]{amsart}

\usepackage{amsmath,amssymb,amsthm}
\usepackage{graphicx}
\usepackage[hidelinks]{hyperref}
\usepackage[margin=3cm]{geometry}
\usepackage{overpic}
\usepackage{tikz-cd}
\usepackage{needspace}
\usepackage{float}

\newtheorem{theorem}{Theorem}[section]
\newtheorem{lemma}[theorem]{Lemma}
\newtheorem{corollary}[theorem]{Corollary}
\theoremstyle{definition}
\newtheorem{definition}[theorem]{Definition}
\theoremstyle{remark}
\newtheorem{remark}[theorem]{Remark}

\newcommand{\Z}{\mathbb Z}
\newcommand{\R}{\mathbb R}
\newcommand{\Fix}{\operatorname{Fix}}

\newcommand{\Kzero}{K_{m,r}}
\newcommand{\Kdt}{T_{m,r}}

\newcommand{\draftfigure}[2]{%
  \IfFileExists{#1}{\includegraphics[width=.86\linewidth]{#1}}{%
    \fbox{\parbox[c][35mm][c]{.82\linewidth}{\centering\small #2\\[4pt]
    \texttt{\detokenize{#1}}}}}}

\title[Alternating transvergent diagrams]
{On alternating transvergent diagrams}
\author{Paolo Lisca}
\address{Dipartimento di Matematica, Largo Bruno Pontecorvo 5, 56127 Pisa, Italy}

\begin{document}

\begin{abstract}
For a knot $K$, let $s(K)$ be the number of equivalence classes of strong
inversions of $K$ realizable by alternating transvergent diagrams.
We prove that each of the values $0$, $1$ and $2$ is attained by infinitely
many hyperbolic two-bridge knots. In particular, we exhibit a family of
knots with two inequivalent strong inversions, exactly one of which can
be realized by an alternating transvergent diagram. For an explicit
two-parameter family with $s(K)=0$, we also determine the equivariant
crossing number, showing that it
exceeds the ordinary crossing number by one and verifying infinitely
many instances of a conjecture of Lamm. The proofs combine the flyping theorem and a study
of Tait graphs via their cycle matroids with geometric
and topological results on the symmetry groups and
strong inversions of hyperbolic two-bridge knots.
\end{abstract}

\maketitle

\section{Introduction}

Strongly invertible knots and links have long been studied
\cite{Sa86} and have attracted renewed interest in recent
years, particularly in connection with homological and
polynomial invariants
\cite{Wa17, Sn18, LW21, LS22, DMS23, Sa25, CL26, Fr26},
equivariant concordance
\cite{AB21, BI22, DP23-1, DP23-2, DPF23, MP23, DF25, DS26, Ie26}
and invariant surfaces \cite{HHS22}.
Recent work has also addressed diagrammatic representations
\cite{La22, Me25, LE25, Fr26} and equivariant unknotting
numbers \cite{BC26, Za26}. Boyle \cite[Theorem~4.2]{Bo21} 
obtained a classification of involutions of prime alternating links in terms of
basic diagrammatic involutions and flypes.

A strong inversion of a knot $K\subset S^3$ is an orientation-preserving
involution $\tau$ of $S^3$ preserving $K$ setwise and whose fixed-point set
is a circle meeting $K$ in two points. Following Sakuma \cite{Sa86}, 
two strongly invertible knots $(K,\tau)$ and $(K',\tau')$ are equivalent if
there is an orientation-preserving homeomorphism $f$
of $S^3$ taking $K$ to $K'$ and satisfying $f\tau=\tau'f$.
We do not choose an orientation of the knot or a direction 
on the fixed-point circle.

Using the terminology of \cite{Bo21, BI22, La22},
a \emph{transvergent diagram} is a knot diagram
invariant under a reflection of the projection plane combined with the
interchange of overcrossings and undercrossings, such that the associated
half-turn of $S^3$ about the reflection axis is a strong inversion of the
represented knot. In particular, the axis of the strong inversion lies in
the projection plane, in contrast to an intravergent diagram, where the
axis is perpendicular to the projection plane. We say that a transvergent
diagram realizes the corresponding strongly invertible knot.

It is natural to ask whether every strongly invertible
alternating knot admits a diagram which is both alternating
and transvergent. More precisely, one may ask which strong
inversions of an alternating knot can be realized by such
diagrams.

For a knot $K$, define $s(K)$ to be the cardinality of
the set of equivalence classes of strong inversions of $K$
realizable by alternating transvergent diagrams.
By Lemma~2.4, the definition of $s(K)$ is unchanged
if one restricts to reduced alternating transvergent
diagrams.

Two-bridge knots are both alternating and strongly
invertible, and thus provide a natural class of knots
on which to investigate $s(K)$.
By Sakuma's classification \cite[Proposition~3.6]{Sa86},
a hyperbolic two-bridge knot has exactly two equivalence
classes of strong inversions, so for such a knot we have
$s(K)\in\{0,1,2\}$.

Our main result is the following.

\begin{theorem}\label{thm:infinite}
For each $j\in\{0,1,2\}$ there are infinitely many hyperbolic two-bridge
knots $K$ with $s(K)=j$.
\end{theorem}

The case $s(K)=1$ is particularly noteworthy: for such a
hyperbolic two-bridge knot, exactly one of the two classes
of strong inversions can be realized by an alternating
transvergent diagram. In particular, the existence of an
alternating transvergent diagram for a knot does not imply
the existence of such a diagram for every strong inversion
of the knot.

Following Lamm \cite{La22}, we denote by $c_t(K)$ the minimum number
of crossings of a transvergent diagram of $K$, where the minimum is taken
over all strong inversions of $K$. Write $c(K)$ for the ordinary crossing number.
For a prime alternating strongly invertible knot, the classical results
on minimal crossing diagrams (see \cite[Corollary~5.10]{Li97}) give
\begin{equation}\label{eq:ct-s}
 c_t(K)=c(K)\quad\Longleftrightarrow\quad s(K)>0.
\end{equation}
Indeed, a diagram of a prime alternating knot with $c(K)$
crossings is reduced and alternating, and conversely every
reduced alternating diagram has $c(K)$ crossings.
Moreover, by Lemma~\ref{lem:equivariant-reduction}, every
alternating transvergent diagram can be reduced while
preserving the corresponding strong inversion.

In particular, $s(K)$ refines the distinction between knots for which
$c_t(K)=c(K)$ and those for which $c_t(K)>c(K)$, by distinguishing the
classes of strong inversions that can be realized at the ordinary
crossing number.

We use $K(p,q)$ to denote the two-bridge knot of type $(p,q)$, with $p>q>0$,
$p$ odd and $p,q$ relatively prime. Our convention for the mirror image is
immaterial for the statements below, since $s(K)$ is unchanged by taking
mirror images. Recall that a two-bridge knot $K(p,q)$ is a torus
knot if and only if $q\equiv\pm1\pmod p$ \cite{Sch56}.
Since two-bridge knots are prime and alternating,
it follows from Menasco's theorem \cite{Me84}
that $K(p,q)$ is hyperbolic whenever $1<q<p-1$.

For ordinary continued fractions we use the convention
\[
 [a_1,\ldots,a_k]^+=a_1+\frac{1}{[a_2,\ldots,a_k]^+},
 \qquad [a_k]^+=a_k.
\]
Lamm \cite[Proposition~4.1 and Conjecture~4.2]{La22}
showed that a two-bridge knot $K$ satisfies
$c_t(K)=c(K)$ if it can be represented, up to mirror
image, by a fraction admitting a positive continued
fraction expansion $[a_1,\ldots,a_k]^+$ satisfying
one of two conditions: either $k$ is even and all
even-indexed coefficients are even, or $k$ is odd
and the coefficients form a palindrome with odd
central coefficient. He conjectured that the
existence of such an expansion is also necessary.
In particular, he conjectured that the knot $6_3$ has no transvergent diagram with six
crossings, and suggested studying the knots with $c_t(K)=c(K)+1$.
Nanasawa \cite[Example~2]{Na23} obtained the upper bound 
$c_t(6_3)\leq 7$. 

Samuele Soria developed an algorithm based on the exhaustive generation of 
symmetric plane graphs and obtained a computational verification of 
the equality $c_t(6_3)=7$ \cite{So26}. 
The present paper provides a theoretical proof of this equality 
and extends it to an infinite two-parameter family of two-bridge knots. 
More generally, we determine both $s(K)$ and $c_t(K)$
for two explicit families of two-bridge knots. 

\Needspace{10\baselineskip}
\begin{theorem}\label{thm:main}
Let $m,r\geq 2$ be integers.
\begin{enumerate}
\item If $m\equiv r\pmod 2$, the two-bridge knot
$\Kzero=K(m(2r+1)+r+1,2r+1)$ satisfies
\[
 s(\Kzero)=0,\qquad c_t(\Kzero)=c(\Kzero)+1=m+r+3.
\]
\item If $r$ is even, the double twist knot $\Kdt=K(mr+1,r)$ satisfies
\[
 s(\Kdt)=\begin{cases}
 1 & \text{if $m$ is odd},\\
 2 & \text{if $m$ is even}.
 \end{cases}
\]
In both cases $c_t(\Kdt)=c(\Kdt)=m+r$.
\end{enumerate}
\end{theorem}

\begin{proof}[Proof of Theorem~\ref{thm:infinite} assuming Theorem~\ref{thm:main}]
Fix $r=2$ and let $m$ vary through the appropriate
parity in each part of Theorem~\ref{thm:main}.
The determinants, namely the numerators of the
corresponding two-bridge fractions, are strictly
increasing within each of the three families.
Moreover, since $1<q<p-1$, all these knots are
hyperbolic.
\end{proof}

Theorem~\ref{thm:main}(1) shows that the knots in an infinite family
admit no alternating transvergent diagrams, in agreement
with Lamm's conjecture. This family includes the knots
$6_3$, $8_7$ and $8_9$ mentioned by Lamm, corresponding
to $(m,r)=(2,2)$, $(4,2)$ and $(3,3)$, respectively.
The equality $c_t(K)=c(K)+1$ gives more information
than the conjecture itself would provide for these knots.

Theorem~\ref{thm:main}(2) shows that both $s(K)=1$ and $s(K)=2$
occur within the family of double twist knots.
The diagrams constructed in the latter case are doubly
transvergent in the sense of Lamm and Eisermann,
who studied such diagrams in connection with their
simultaneous crossing number \cite{LE25}.

The main observation underlying our proofs is that
the abstract Tait graphs of the diagrams under
consideration are determined by their cycle matroids.
This makes it possible to study the reflection
symmetries of all reduced alternating diagrams of
the knots in question by analyzing the automorphisms
and equivariant embeddings of just two families of
multigraphs.

\subsection*{Acknowledgements} 
The author acknowledges the MIUR Excellence Department Project awarded to 
the Department of Mathematics, University of Pisa, CUP I57G22000700001.
The author is a member of the GNSAGA research group (INdAM).

\subsection*{AI disclosure} 
ChatGPT (OpenAI) was used to assist with English-language
editing, expository organization, bibliographic searches,
and the discussion and checking of mathematical arguments.
The author has independently verified all mathematical
statements, proofs, and references and takes full
responsibility for the content of the paper.

\section{Preliminaries}\label{sec:prelim}

All graphs considered below are finite multigraphs. 
The length of a path is the number of its edges. 
A cycle is a simple closed edge path; in particular, two distinct parallel edges form a
cycle of length two. A Hamiltonian cycle is a cycle containing every vertex
of the graph. An isomorphism of cycle matroids is a bijection of
edge sets carrying cycles to cycles in both directions. Two graphs
related by such a bijection are called \emph{2-isomorphic}. 
An isomorphism of cycle matroids between connected
graphs takes spanning trees to spanning trees, since
these correspond to maximal acyclic sets of edges.
In particular, connected $2$-isomorphic graphs have
the same number of vertices. Following
Yu \cite{Yu91}, we use the following terminology.

\begin{definition}
A connected graph $G$ is \emph{cycle-determined} if every connected graph
2-isomorphic to $G$ is isomorphic to $G$.
\end{definition}

The two Tait graphs of a connected reduced alternating diagram are
planar duals, and neither has loops or bridges. We will use the
following consequence of the flyping theorem \cite{MT93} and the
correspondence between diagram mutation and graph 2-isomorphism
\cite[Proposition~3.1]{CK08}.

\begin{lemma}\label{lem:tait}
Let $D_0$ and $D$ be reduced alternating diagrams of the same prime knot, and
let $G_0$ be one of the Tait graphs of $D_0$. If $G_0$ is
cycle-determined, then one of the Tait graphs of $D$ is isomorphic to
$G_0$ as an abstract multigraph. Moreover the checkerboard coloring can
be chosen so that the constant Tait sign agrees with that of $G_0$.
\end{lemma}

\begin{proof}
By the flyping theorem \cite{MT93}, the diagrams are
related by flypes and isotopies. Since flypes are
particular mutations, by \cite[Proposition~3.1]{CK08},
transporting the checkerboard coloring along the flypes
yields a Tait graph $G$ of $D$ which is $2$-isomorphic
to $G_0$ and has the same constant sign.
The conclusion follows from the definition of
cycle-determined.
\end{proof}

We work on the projection sphere $S^2$, compactifying the projection
plane when necessary. A reflection of $S^2$ is an involution conjugate
to the reflection in a great circle. Its fixed-point set is a circle
$\ell$, and it exchanges the two complementary open disks.

\begin{lemma}\label{lem:equivariant-tait}
Suppose that a reduced alternating transvergent diagram $D$ realizes
$(K,\tau)$ and that $\rho$ is the associated reflection of the projection
sphere, with fixed circle $\ell$.
\begin{enumerate}
\item Either Tait graph of $D$ can be embedded in $S^2$ so that it is
invariant under $\rho$ and meets $D$ only at the crossings.
\item For either such embedding $G$, the fixed circle $\ell$ is not
contained in $G$.
\item Conversely, a reflection-invariant embedded graph with
constant Tait sign determines an alternating diagram
invariant under the composition of the reflection
with the simultaneous reversal of all crossings.
Moreover, equivariantly equivalent signed spherical
Tait graphs determine equivalent strongly invertible
knots whenever the corresponding involutions are
strong inversions.
\end{enumerate}

\end{lemma}

\begin{proof}
In the plane, the reflection preserves the unbounded region and hence
both checkerboard colors. The usual construction of a Tait graph can
therefore be carried out equivariantly: choose a vertex and arcs to the
incident crossings in each region, making the choices equivariantly for
pairs of exchanged regions. In a preserved region, use a small invariant
truncated disk inside the region, with marked boundary points at the
incident crossing corners. The restriction of the reflection to this
disk is an orientation-reversing disk involution, whose fixed set is a
proper arc. Choose the vertex on this arc, and draw the radial arcs in
one half of the disk, reflecting them to the other half. The arcs to
fixed marked points lie on the fixed arc. Extending to the crossings
produces the desired graph. This construction may equivalently be
performed in the disks obtained by removing an invariant regular
neighborhood of the underlying $4$-valent graph of $D$ in $S^2$.

At a crossing on $\ell$, the reflection interchanges
the two branches, since the strong inversion reverses
the normal coordinate to the projection sphere. Thus neither of the two
points of the lifted knot over that crossing belongs to $\Fix(\tau)$.
The two fixed points of the strong inversion consequently project to
regular points of $D$ on $\ell$. They do not belong to $G$, proving (2).

For (3), take a $\rho$-invariant regular neighborhood of $G$
consisting of vertex disks and edge bands, and construct the
medial diagram by inserting a crossing with the prescribed
Tait sign in each band. Since reflection reverses the orientation
of $S^2$ and preserves the Tait signs, the resulting diagram
is invariant under reflection followed by the simultaneous
reversal of all crossings. Any two such regular neighborhoods
are related by an equivariant isotopy, and the corresponding
medial diagrams are equivariantly isotopic. 
The knot obtained by lifting the diagram to a product
neighborhood $S^2\times[-1,1]$ of the projection sphere
$S^2=S^2\times\{0\}$ is invariant under the involution
\[
  (z,t)\longmapsto(\rho(z),-t).
\]
This involution extends over $S^3$ by exchanging
the two complementary balls. An equivariant orientation-preserving
homeomorphism of the signed graphs extends to the medial diagrams and
then, by the product construction in the thickened sphere and extension
over the balls, to an orientation-preserving equivariant homeomorphism
of $S^3$. The resulting involution is a strong inversion if its fixed
circle meets the lifted knot in two points.
\end{proof}

\begin{lemma}\label{lem:equivariant-reduction}
Given an alternating transvergent diagram of a strongly
invertible knot $(K,\tau)$, there is an equivariant
isotopy of $K$ resulting in a knot whose diagram is
reduced, alternating and transvergent.
\end{lemma}

\begin{proof}
Let $\Gamma$ be the underlying $4$-valent graph of the diagram,
let $\rho$ be the reflection of the projection sphere and let
$\ell$ be its fixed circle. Suppose that $c$ is a nugatory
crossing. We distinguish two cases.

If $c\notin\ell$, then $\rho(c)$ is also a nugatory crossing.
Let $A$ be the component of $\Gamma\setminus\{c\}$ not
containing $\rho(c)$. We claim that
$A\cap\rho(A)=\emptyset$. Indeed, a point in the intersection
could be joined to $\rho(c)$ by a path disjoint from $c$,
contradicting the definition of $A$.
In particular, $A$ is disjoint from $\ell$, and its closure
is contained in one of the two open hemispheres bounded
by $\ell$.

We may choose a disk in that hemisphere cutting
off the portion of the diagram corresponding to $A$.
Such a disk can be obtained by taking a regular
neighborhood of $A$, truncated near $c$, in the open
hemisphere containing $A$, and filling all complementary
disks except the one containing $c$. The latter contains
$\ell$, since the other component of $\Gamma\setminus\{c\}$
meets $\ell$.
The disk and its reflected image are disjoint, so the usual
operations eliminating $c$ and $\rho(c)$ can be performed
simultaneously by an equivariant isotopy.

Suppose now that $c\in\ell$. The reflection $\rho$ preserves
each of the two components of $\Gamma\setminus\{c\}$.
Indeed, if it interchanged them, the diagram would have no
regular points on $\ell$, contradicting the fact that $\tau$
has two fixed points on $K$.

As in the case $c\notin\ell$, we can choose a disk
cutting off one of the two portions of the diagram
separated by $c$. Since in this case the corresponding
component is $\rho$-invariant, its regular neighborhood
can be chosen $\rho$-invariant, and hence so can the disk.

After an equivariant change of coordinates, the usual
operation eliminating the nugatory crossing consists in
rotating the corresponding tangle ball through an angle
$\pi$ about the axis of the strong inversion, interpolating
the rotation to the identity across a collar of its
boundary. The direction of rotation is chosen so as to
cancel the half-twist corresponding to $c$.
Since rotations about the same axis commute, this operation
is realized by an equivariant isotopy. See Figure~\ref{fig:cross-elim}.

\begin{figure}[H]
    \centering
    \includegraphics[width=0.7\linewidth]{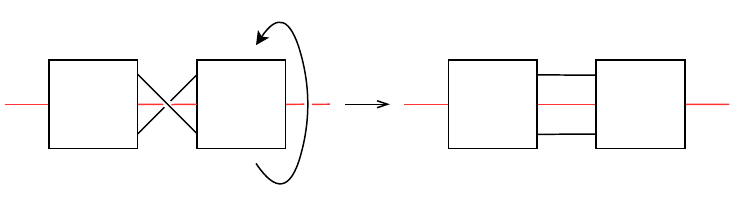}
    \caption{Equivariant elimination of a nugatory crossing
on the symmetry axis.}
    \label{fig:cross-elim}
\end{figure}

In both cases the elimination of a nugatory crossing
preserves alternation: the rotation interchanges
overcrossings and undercrossings in the rotated portion,
so that alternation is preserved also at the two joins
with the remaining portion of the diagram.
Repeating the argument until no nugatory crossings
remain proves the lemma.
\end{proof}

We recall a convenient description of the Tait graphs of standard
alternating two-bridge diagrams. Write $p/q$ as a Hirzebruch--Jung
continued fraction
\[
 [a_1,\ldots,a_k]^-=a_1-\cfrac{1}{a_2 - \cfrac{1}{\ddots -\cfrac{1}{a_k}}},
 \qquad a_i\geq2.
\]
One Tait graph has vertices $v_0,\ldots,v_k$, a single edge between
$v_i$ and $v_{i+1}$ for $1\leq i<k$, and edges between $v_0$ and $v_i$
so that $v_i$ has degree $a_i$ for $i\geq1$. The path
$v_1,\ldots,v_k$ is drawn along a line and the edges incident to $v_0$
on one side of it. See \cite[Section~3, Figure~2]{Ow18}.
The diagram obtained from this graph with constant Tait sign is a
standard alternating diagram of $K(p,q)$ (up to mirror conventions).

\section{A family with no alternating transvergent diagrams}
\label{sec:zero}

\begin{figure}[htbp]
 \centering
 \begin{overpic}[height=3.5cm]{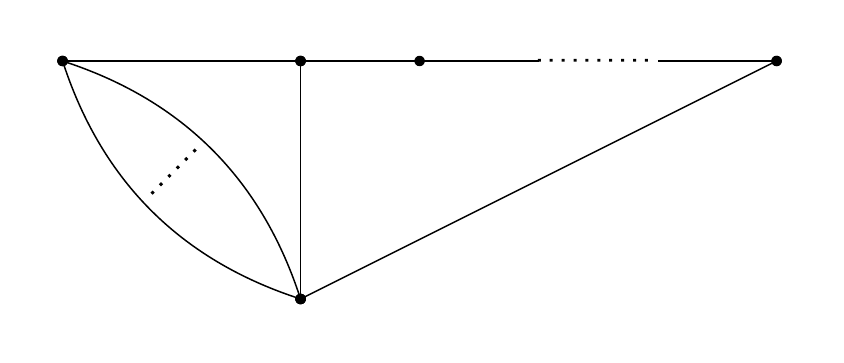}
 \put(6,38){$A$}
 \put(33.5,2){$B$}
 \put(33.5,38){$C$}
 \put(48,37){$\overbrace{\phantom{\hspace{37mm}}}^{\textstyle r-1\ {\rm vertices}}$}
 \end{overpic}
 \caption{The graph $\Gamma_{m,r}$. The Hamiltonian cycle consists of
 one $AB$ edge, the edge $AC$, and the path $P$.}
 \label{fig:gamma}
\end{figure}

For $m,r\geq2$, let $\Gamma_{m,r}$ be the multigraph with distinguished
vertices $A,B,C$, with $m$ parallel edges joining $A$ to $B$, a single
edge $AC$, a single edge $BC$, and a path $P$ of length $r$ from $B$ to
$C$, internally disjoint from $A,B,C$. See Figure~\ref{fig:gamma}.

\begin{lemma}\label{lem:gamma}
Let $m,r\geq2$. Then:
\begin{enumerate}
\item $\Gamma_{m,r}$ is cycle-determined.
\item No embedding of $\Gamma_{m,r}$ in $S^2$ is invariant under a
reflection of $S^2$.
\end{enumerate}
\end{lemma}

\begin{proof}
Let $G$ be a connected graph 2-isomorphic to $\Gamma_{m,r}$, and choose
an isomorphism of their cycle matroids. Since spanning trees
correspond under this isomorphism, $G$ has the same number $r+2$ 
of vertices as $\Gamma_{m,r}$. A Hamiltonian cycle $H$ in $\Gamma_{m,r}$ consists of
one of the $AB$ edges, the edge $AC$ and the path $P$.
Its image $H'$ is a cycle of length $r+2$, hence Hamiltonian in $G$.
The images of the other $m-1$ edges $AB$ are parallel to the image of the
chosen $AB$ edge, by preservation of cycles of length two. The images of
that edge, $AC$ and $BC$ form a triangle, so the first two are consecutive
edges of $H'$, and the third joins their noncommon endpoints.
These are all the edges of $G$. Consequently $G\cong\Gamma_{m,r}$,
proving (1).

For (2), observe that
\[
 \deg(A)=m+1,\qquad \deg(B)=m+2,\qquad \deg(C)=3,
\]
and all internal vertices of $P$ have degree two. Thus $B$ is fixed
by every automorphism. The vertices $A$ and $C$ are also fixed: when
$m=2$, their degrees coincide, but only $A$ is incident to parallel
edges. It follows that every vertex of $P$ is fixed, since $P$ is the
unique $B$--$C$ path whose internal vertices have degree two and whose
length is $r\geq2$. In particular, the edges $AC$ and $BC$ and every
edge of $P$ are preserved individually.

If a reflection preserved an embedding of $\Gamma_{m,r}$, each of
these edges would be fixed pointwise, because an involution of an
interval fixing its endpoints is the identity. The embedded circle
$P\cup BC$ would be contained in the fixed circle $\ell$ of the
reflection, and would therefore equal $\ell$. But the edge $AC$
would also have to lie in $\ell$, which is impossible since its
interior is disjoint from $P\cup BC$ (and $A\notin P\cup BC$).
\end{proof}

\begin{proof}[Proof of Theorem~\ref{thm:main}(1)]
The identities
\[
 \frac{m(2r+1)+r+1}{2r+1}
 =[m,1,1,r]^+
 =[m+1,3,\underbrace{2,\ldots,2}_{r-1}]^-
\]
follow by direct calculation. The numerator is odd exactly when $m$ and
$r$ have the same parity; the numerator and denominator are clearly coprime.

By the two-bridge graph construction recalled in Section~\ref{sec:prelim},
the standard alternating diagram of $\Kzero$ has $\Gamma_{m,r}$ as one
of its Tait graphs: identify $v_0=B$, $v_1=A$, $v_2=C$, and the remaining
vertices with the internal vertices of $P$. This diagram is reduced,
since the graph has neither loops nor bridges.

Suppose $\Kzero$ admitted an alternating transvergent diagram.
By Lemma~\ref{lem:equivariant-reduction}, we may assume
that this diagram is reduced. 
Lemmas~\ref{lem:tait} and \ref{lem:gamma}(1) imply that one of its Tait
graphs is isomorphic to $\Gamma_{m,r}$. By Lemma~\ref{lem:equivariant-tait}(1)
it has a reflection-invariant embedding in $S^2$, contradicting
Lemma~\ref{lem:gamma}(2). Hence $s(\Kzero)=0$. Since the standard diagram
is reduced and alternating, $c(\Kzero)=m+r+2$. By Equation~\eqref{eq:ct-s},
\[
 c_t(\Kzero)\geq m+r+3.
\]

To obtain an upper bound, put $p=m(2r+1)+r+1$ and $q=2r+1$. 
The fraction $p/(p-q)$ represents the
mirror image of $\Kzero$. With our continued fraction convention, 
now allowing negative coefficients, we have
\[
 \frac{p}{p-q}= 1 + \frac{1}{\dfrac{p}{q}-1} =
 [1,m-1,1,1,r]^+
 =\begin{cases}
 [1,m,-2,-r]^+ & \text{if $m,r$ are even},\\
 [1,m-1,2,-(r+1)]^+ & \text{if $m,r$ are odd}.
 \end{cases}
\]
Both expansions have even length and even coefficients
in the even positions. Hence the construction illustrated
in \cite[Figure~5]{La22}, which does not require the
coefficients to be positive, yields a transvergent
diagram with $m+r+3$ crossings. Thus, in either case, there is a transvergent
diagram of the mirror image, and hence one of $\Kzero$, with $m+r+3$
crossings. Since $c_t$ is unchanged by mirroring,
\[
 m+r+3\leq c_t(\Kzero)\leq m+r+3.
\]
This proves the asserted equalities.
\end{proof}

\section{Double twist knots}\label{sec:double}

\begin{figure}[htbp]
 \centering
 \begin{overpic}[height=3.5cm]{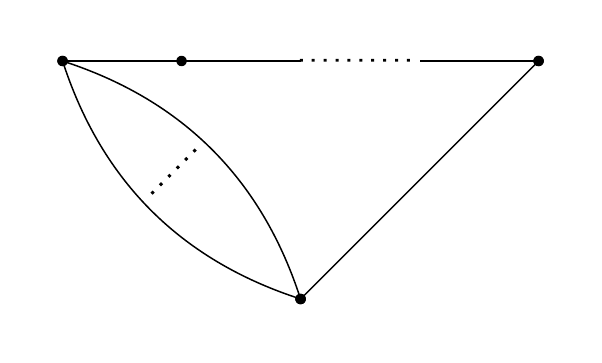}
\put(8,52.5){$A$}
\put(48,3){$C$}
\put(28,52){$\overbrace{\phantom{\hspace{37mm}}}^{\textstyle r-1\ {\rm vertices}}$}
 \end{overpic}
 \caption{The graph $G_{m,r}$. 
 }
 \label{fig:G}
\end{figure}

Let $G_{m,r}$ be the multigraph with two distinguished vertices $A,C$
joined by $m$ parallel edges and by an internally disjoint path $P$ of
length $r$, where $m,r\geq2$. See Figure~\ref{fig:G}. 

The identity
\[
 \frac{mr+1}{r}=[m,r]^+
 =[m+1,\underbrace{2,\ldots,2}_{r-1}]^-
\]
shows that $G_{m,r}$ is one of the Tait graphs of a standard alternating
diagram of the double twist knot $\Kdt=K(mr+1,r)$ whenever $mr$ is even. 
This diagram is reduced. 

\begin{lemma}\label{lem:double-rigid}
For $m,r\geq2$, the graph $G_{m,r}$ is cycle-determined.
\end{lemma}

\begin{proof}
If a connected graph $G$ is 2-isomorphic to $G_{m,r}$, it has $r+1$
vertices by preservation of spanning trees. The Hamiltonian cycle in
$G_{m,r}$ formed by one $AC$ edge and $P$ maps to a Hamiltonian cycle
in $G$. By preservation of cycles of length two, all remaining $m-1$
edges map to edges parallel to the image of the chosen $AC$ edge.
This describes $G$ completely, so $G\cong G_{m,r}$.
\end{proof}

\begin{figure}[H]
\centering
\begin{overpic}[height=4cm]{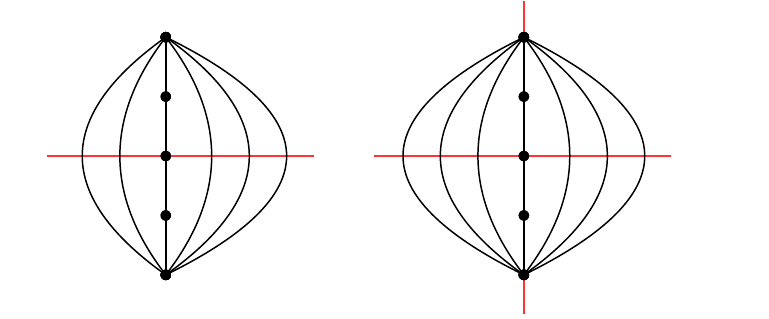}
\put(23.5,37){$A$}
\put(23.5,3){$C$}
\put(70,37){$A$}
\put(70,3){$C$}
\put(22.5,22){$B$}
\put(69,22){$B$}
\end{overpic}
\caption{Symmetric embeddings of $G_{m,r}$ for $(m,r)=(5,4)$ (left) and $(m,r)=(6,4)$ (right).
}
\label{fig:axes}
\end{figure}

Suppose henceforth that $r$ is even. Embed $G_{m,r}$ in the plane with
$A$ and $C$ on the $y$-axis, symmetrically placed with respect to the
$x$-axis, and $P$ contained in the $y$-axis. Arrange the parallel edges
as arcs symmetric with respect to the $x$-axis, with 
$(m-1)/2$ arcs on one side of the $y$-axis and $(m+1)/2$ on the other 
if $m$ is odd and $m/2$ on each side if $m$ is even. See Figure~\ref{fig:axes}. 

Denote by $D_{m,r}$ the alternating medial diagram of this embedding, 
with the appropriate constant Tait sign. It is a diagram of $\Kdt$: 
all spherical embeddings of $G_{m,r}$ are
equivalent by an orientation-preserving homeomorphism when the parallel
edges are unlabeled. Indeed, the graph consists of $m+1$ internally
disjoint $A$--$C$ paths, just one of which has internal vertices; their
cyclic order at one endpoint determines the opposite order at the other.
A cyclic order-preserving matching of these paths extends over the
complementary disks. In particular the embedding above is equivalent
to the standard two-bridge embedding.

\begin{figure}[H]
\centering
\includegraphics[height=4cm]{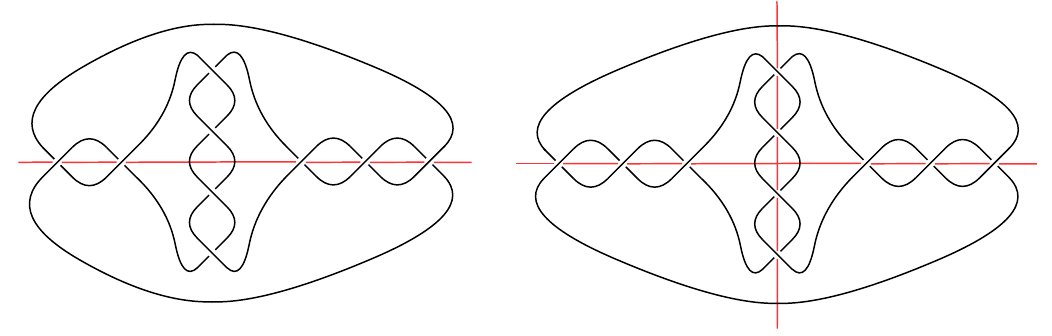}
\caption{Alternating transvergent diagrams of $T_{m,r}$ for $(m,r)=(5,4)$ (left) and $(m,r)=(6,4)$ (right).
The $x$-axis is an axis of strong inversion in both cases; for even $m$
the $y$-axis is a second axis of strong inversion.
}
\label{fig:dt-diagrams}
\end{figure}

The half-turn about the $x$-axis defines a strong inversion $\tau_x$ of
$\Kdt$. To see this directly, use the disk-and-band construction of
Lemma~\ref{lem:equivariant-tait}(3). The $x$-axis passes through the
midpoints of the $m$ parallel edges, giving $m$ fixed crossings of the
projection, and through the disk of the middle vertex $B$ of $P$.
It meets the boundary of this vertex disk at two regular points of the
medial diagram, and meets the diagram nowhere else. These two regular
points are precisely the fixed points of the lifted knot. 
See Figure~\ref{fig:dt-diagrams}. 

\begin{lemma}\label{lem:odd-reflection}
Suppose $m\geq3$ is odd and $r\geq2$ is even.
Every alternating transvergent diagram of $\Kdt$
realizes $(\Kdt,\tau_x)$.
\end{lemma}

\begin{proof}
Let $D$ be such a diagram. By
Lemma~\ref{lem:equivariant-reduction}, we may assume
that $D$ is reduced. Let $\rho$ be its reflection,
with fixed circle $\ell$. By Lemmas~\ref{lem:tait}, \ref{lem:equivariant-tait}(1)
and \ref{lem:double-rigid}, a Tait graph of $D$ is a
reflection-invariant spherical embedding of $G_{m,r}$, with the same
constant Tait sign as that used for $D_{m,r}$.

The vertices $A$ and $C$ have degree $m+1$, while all other vertices
have degree two. Therefore $\rho$ either fixes both $A$ and $C$ or
exchanges them.

In the first case, all vertices and edges of $P$ are fixed individually,
and $P$ is fixed pointwise. Since $m$ is odd, at least one of the parallel
edges is preserved by $\rho$ and hence fixed pointwise. Together with
$P$, it forms a circle contained in $\ell$, and thus equal to $\ell$.
This contradicts Lemma~\ref{lem:equivariant-tait}(2).

In the second case, every $AC$ edge must meet $\ell$, since its endpoints
lie in opposite hemispheres. A fixed point in the interior of an edge
implies that the edge is preserved individually, and the restriction of
$\rho$ to the edge exchanges its endpoints and has a unique fixed point.
The path $P$ is reversed, and its middle vertex $B$ is its unique fixed
point. Thus in either closed hemisphere the graph consists of a tree
with center $A$ or $C$, with $m$ single-edge branches ending on $\ell$
and one branch of length $r/2$ ending at $B$  (see
Figure~\ref{fig:half}).

\begin{figure}[htbp]
\centering
\begin{overpic}[height=3.5cm]{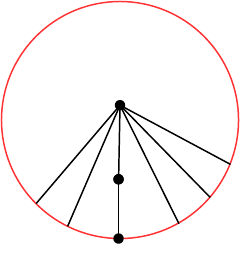}
\put(43,63){$A$}
\put(49,10){$B$}
\put(8,85){$\ell$}
\end{overpic}
\caption{The graph in a hemisphere when the endpoints are exchanged, 
for $(m,r)=(5,4)$. The distinguished branch marks the cyclic order.}
\label{fig:half}
\end{figure}

Up to an orientation-preserving homeomorphism of a disk, there is a
unique such embedding: the distinguished endpoint $B$ fixes a starting
point in the cyclic order of the boundary endpoints, and the other
branches are indistinguishable. A matching preserving this cyclic order
extends over the branches and the complementary disks. Extending by reflection to the opposite
hemisphere gives an equivariant orientation-preserving homeomorphism
between the signed spherical Tait graphs of $D$ and $D_{m,r}$.
Lemma~\ref{lem:equivariant-tait}(3) now gives the claimed equivalence
of strongly invertible knots.
\end{proof}

\begin{lemma}\label{lem:even-reflection}
Suppose $m,r\geq2$ are both even. The diagram $D_{m,r}$ realizes two
inequivalent strong inversions of $\Kdt$.
\end{lemma}

\begin{proof}
In this case the embedding in Figure~\ref{fig:axes} can be chosen
invariant under reflections in both coordinate axes. The corresponding
medial diagram can also be chosen invariant under both reflections
combined with reversal of crossing information, by taking vertex disks
and edge bands invariant under the group generated by the reflections.
The $x$-axis gives the strong inversion $\tau_x$ described above.
The $y$-axis contains the path $P$, which is fixed pointwise, and the
parallel edges are exchanged in pairs. In the medial diagram the only
regular intersections with the $y$-axis are the two points just beyond
the ends of $P$, at the outer ends of the disks of $A$ and $C$; its other
intersections are the crossings along $P$. Hence the half-turn about
the $y$-axis gives another strong inversion $\tau_y$.

The two lifts can be made simultaneously using the usual
planar height model for the diagram, choosing a smooth
realization of $T_{m,r}$. In coordinates on $\R^3$,
they are the half-turns
\[
 \tau_x(x,y,z)=(x,-y,-z),\qquad
 \tau_y(x,y,z)=(-x,y,-z).
\]
Since $\tau_x$ and $\tau_y$ are distinct commuting
involutions, they generate a group
\[
 G=\langle\tau_x,\tau_y\rangle
 \cong\Z/2\Z\times\Z/2\Z.
\]
It remains to show that $(T_{m,r},\tau_x)$ and
$(T_{m,r},\tau_y)$ are inequivalent as strongly
invertible knots. 

Let $M=S^3\setminus T_{m,r}$, equipped with its
complete finite-volume hyperbolic metric $h$.
By \cite[Proposition~4.1]{ALSS20}, the group
$\operatorname{Isom}^+(M)$ is isomorphic to
$\Z/2\Z\times\Z/2\Z$ provided that
$q^2\not\equiv1\pmod p$, where $p=mr+1$ and $q=r$.
To see that this condition is satisfied, observe
that $mr\equiv-1\pmod p$. If $r^2\equiv1\pmod p$,
multiplying $mr\equiv-1\pmod p$ by $r$ would
give $m\equiv-r\pmod p$, contrary to
$0<m+r<mr+1$. Hence
\[
 \operatorname{Isom}^+(M)
 \cong\Z/2\Z\times\Z/2\Z.
\]
By Mostow--Prasad rigidity, restriction to $M$
induces a homomorphism
\[
 \Phi\colon\operatorname{Homeo}^+(S^3,T_{m,r})
 \longrightarrow\operatorname{Isom}^+(M).
\]
Averaging the hyperbolic metric $h$ over $G$ yields
a $G$-invariant Riemannian metric $g$, which is
complete since $g\geq h/|G|$.
Moreover, $(M,h)$ is a finite-volume locally symmetric
space of strictly negative curvature, and hence has
no local torus factors.
Therefore, $(M,g)$ satisfies the hypotheses of
\cite[Theorem~1]{Av13}, and the natural homomorphism
\[
 \operatorname{Isom}(M,g)
 \longrightarrow \operatorname{Out}(\pi_1(M))
\]
is injective. Since $G$ is a subgroup of 
$\operatorname{Isom}^+(M,g)$, the induced homomorphism
$G\to\operatorname{Out}(\pi_1(M))$ is injective.
By Mostow--Prasad rigidity, each element $\gamma\in G$
is homotopic on $M$ to the isometry $\Phi(\gamma)$
and hence induces the same outer automorphism of
$\pi_1(M)$. Thus the injectivity of the natural
homomorphism $G\to\operatorname{Out}(\pi_1(M))$
implies that of $\Phi|_G$.

Hence $\Phi(\tau_x)$ and $\Phi(\tau_y)$ are distinct
elements of an abelian group and therefore cannot
be conjugate. This proves that $\tau_x$ and $\tau_y$
are inequivalent.
\end{proof}

\begin{remark}
The inequivalence of $\tau_x$ and $\tau_y$ could also
be deduced from the description of the symmetry groups
of hyperbolic two-bridge knots given in the proof of
\cite[Proposition~3.6]{Sa86}.
Since that description ultimately relies on an
unpublished result of Conway, we have used instead
the description of the isometry groups given in
\cite{ALSS20}, together with the general result of Avramidi
\cite[Theorem~1]{Av13} on group actions on locally
symmetric spaces.
\end{remark}

\begin{proof}[Proof of Theorem~1.2(2)]
The diagram $D_{m,r}$ constructed above realizes
at least one strong inversion of $T_{m,r}$.
By Lemma~4.2, if $m$ is odd, every alternating
transvergent diagram of $T_{m,r}$ realizes the same
class of strong inversions, so $s(T_{m,r})=1$.
If $m$ is even, Lemma~4.3 gives $s(T_{m,r})=2$,
since by Sakuma's classification
\cite[Proposition~3.6]{Sa86} a hyperbolic two-bridge
knot has exactly two classes of strong inversions.
Finally, $D_{m,r}$ is a reduced alternating
transvergent diagram with $m+r$ crossings.
Therefore
\[
 c_t(T_{m,r})=c(T_{m,r})=m+r.\qedhere
\]
\end{proof}

\begin{remark}
The case of even $m$ and odd $r$ can be obtained from the odd--even case
by exchanging $m$ and $r$: since $mr\equiv-1\pmod{mr+1}$, the two
fractions $[m,r]^+$ and $[r,m]^+$ represent mirror images under the
usual two-bridge classification. In particular, $s(T_{m,r})=1$ also in this case.
\end{remark}

\section{An observation on amphichiral two-bridge knots}

\begin{corollary}\label{cor:amphi}
If $K$ is a hyperbolic amphichiral two-bridge knot, then $s(K)\in\{0,2\}$.
\end{corollary}

\begin{proof}
Let $\tau_1$ and $\tau_2$ represent the two equivalence classes of strong
inversions of $K$. By \cite[Proposition~3.4(2)]{Sa86},
$(K,\tau_1)$ is equivalent to the mirror image of $(K,\tau_2)$.
Taking the mirror image of a diagram preserves the properties of being
alternating and transvergent. Thus one of these two classes can be
realized by such a diagram if and only if the other can.
\end{proof}

\end{document}